\documentclass[10pt]{amsart}
\usepackage{amssymb,amsmath,amsthm,amsfonts,color,esint}
\usepackage{mathrsfs,dsfont,a4wide}

\theoremstyle{plain}
\newtheorem{theorem}{Theorem}[section]

\theoremstyle{definition}
\newtheorem{remark}[theorem]{Remark}

\newcommand{\js}{{\mathcal J}}
\newcommand{\leb}{{\mathcal L}}

\newcommand{\es}{{\mathcal E}}

\newcommand{\R}{{\mathbb R}}

\newcommand{\ii}{{\mathfrak i}}

\newcommand{\Om}{\Omega}

\newcommand{\weak}{\rightharpoonup}

\newcommand{\ph}{\varphi}

\newcommand{\bel}[1]{\begin{equation}\label{#1}}
\newcommand{\ee}{\end{equation}}

\renewcommand{\Omega}{\varOmega}
\renewcommand{\Gamma}{\varGamma}

\definecolor{verde}{RGB}{50,150,80}

\title [A non-polyconvex quasiconvex function]{A simple example of a quasiconvex and not polyconvex function} 
\author[G. Francfort] {Gilles A. Francfort} 
\address{Flatiron Institute, 362 Fifth Avenue, New York, NY10010}
\email{gfrancfort@flatironinstitute.org}
\begin{document} 

%\vskip .2truecm
\begin{abstract}
\small{This note provides an example of a  quasiconvex function on $\R^{N\times N}$ with super-quadratic growth which is not polyconvex in any dimension
$N\ge 3$. The cases  $N=2$ and/or of a function with (sub-)quadratic growth have been previously treated in several works \cite{ball1985,  sverak1991, dacorogna2008}.

 \noindent  {\it Mathematics subject classification 2020} :  35Q74, 49J45, 74B20, 74G65}
\end{abstract}

\maketitle

\section{Background}

Ever since  J.M. Ball proposed to view elastic equilibrium as a minimization problem \cite{ball1976}, the question of 
lower semi-continuity of functionals of the form
\bel{15}
u\in W^{1,p}(\Om;\R^N) \mapsto \js(u):=\int_\Om W(\nabla u) dx
\ee
where $\Om\subset\R^N$ is a bounded, open and Lipschitz domain, has been viewed as central  in the (applied) Calculus of Variations. As a corollary  the notion of quasiconvexity  becomes  pivotal when considering such functionals as explained below.

A Borel measurable  function $W:\R^{N\times N} \to \overline\R:=\R\cup\{+\infty\}$, locally bounded below, is called $W^{1,p}$-quasiconvex ($1\le p\le\infty$) if it satisfies, for some open bounded subset $E$ with $\leb^N(\partial E)=0$ and for every $\xi\in \R^{N\times N}$,
  \bel{1}
W(\xi)=\min_\ph\left\{\fint_E  W(\xi+\nabla \ph) dx:\ph\in W^{1,p}_0(E;\R^N)\right\}.
\ee
The choice of $E$ in that definition is irrelevant and, if $W$ is finite-valued, the condition $\leb^N(\partial E)=0$ is also unnecessary;
see e.g. \cite[Prop. 2.3 and (2.2)]{ball.murat1984} or \cite[P. 128-129]{meyers1965}. Further, if $W$ is continuous and 
\bel{2}
|W(\xi)|\le C(1+|\xi|^p), \xi\in\R^{N\times N}
\ee
for some $C>0$ and some $p$ with $1\le p<\infty$, then $W^{1,p}$-quasiconvexity is equivalent to $W^{1,\infty}$-quasiconvexity (see e.g. \cite[Prop. 2.4 (i)]{ball.murat1984}).

A function $W$ will be simply called quasiconvex if it satisfies
 \bel{3}
\int_{\R^N}  (W(\xi+\nabla \ph)-W(\xi)) dx\ge 0, \mbox{ for all }\ph\in C^\infty_0(\R^N;\R^N)
\ee
in lieu of  \eqref{1}. 

That quasiconvexity  is relevant to the issue of energy minimization for energies of the type \eqref{15}  resides  in the following equivalence, valid in particular for $W$'s that are continuous and satisfy \eqref{2} and for all $p$'s with $1\le p<\infty$,
$$
W \mbox{ is $W^{1,p}$-quasiconvex  iff } \js(u)\le\liminf_n\js(u_n), \forall \{u_n\} \mbox{ with } u_n\stackrel{\rm weakly}{\weak} u \mbox{ in } W^{1,p}(\Om;\R^N)
$$
(see \cite[Statement II.5]{acerbi.fusco1984}). Note that this is but one of the many results that tie quasiconvexity to sequential weak lower semi-continuity for such functionals.

Unfortunately, quasiconvexity is not a local notion:  one can find, for any $r>0$, a smooth function $W_r$ which is not quasiconvex in the sense of \eqref{3}
and such that, for all $\xi\in \R^{N\times N}$, there exists a quasiconvex function $W_\xi$ which coincides with $W_r$ on $B(\xi,r)$
(see \cite[Prop. 2]{kristensen1999}). It is therefore impossible to characterize quasiconvexity through a pointwise condition.

Further, a natural requirement in finite elasticity, akin to non-interpenetration, is that 
\bel{10} W(\xi)=+\infty  \mbox{ if }\det \xi\le 0.
\ee
This restriction prohibits quasiconvex functions that satisfy \eqref{2}. 

This is why one usually resorts in finite elasticity to a subclass of quasiconvex functions, that of polyconvex functions. There are many definitions of polyconvexity. We adopt that in  \cite[Definition 5.1]{dacorogna2008}, that is that there exists a proper, convex, lower semi-continuous function $f: \R^{\tau(N)} \to \overline\R$ with $\tau(N):=\sum_{s=1}^N\begin{pmatrix}N\\s\end{pmatrix}^2$  such that
\bel{6}
W(\xi)=f(\xi,{\rm adj}_1\xi, ...,{\rm adj}_i\xi, ..., {\rm adj}_N\xi=\det\xi)
\ee
where ${\rm adj}_i\xi$ stands for the matrix of all $i\times i$ minors of $\xi$. For such energies, the well-known sequential weak continuity of the minors on $W^{1,p}(\Om;\R^N)$ for  $p> N$ (because these are null-lagrangians)  establishes the sequential weak lower semi-continuity of $\js$ (see Step 2 in the proof of \cite[Theorem 6.1]{ball.murat1984}). Then, since $W^{1,p}$-quasiconvexity is a necessary condition for sequential lower semi-continuity \cite[Cor. 3.2]{ball.murat1984}, we obtain the well-known fact that polyconvex function are $W^{1,p}$-quasiconvex for $p> N$. 

Remark that, because of \eqref{10},  the above definition of polyconvexity would force $f$ to be infinite when its last entry is non positive. In \cite[Theorem 6.1]{ball.murat1984}, a slightly different definition of polyconvexity is proposed for that very reason; the interested reader is invited to consult \cite[Section 3]{ball.horner2024} where a detailed discussion of the determinant restriction is offered. In what follows, we abandon that restriction;  it could easily be restored through e.g. the addition to the energy $W$ of a convex function of $\det\xi$ that blows up as $\det\xi\searrow 0^+$.

The object of this note is  the reciprocal of the  assertion that polyconvexity implies quasiconvexity. In other words we ask whether a $W^{1,p}$-quasiconvex function is necessarily polyconvex. The answer to that question is known to be negative but the examples are few. Let us briefly list those to the best of our knowledge.

If $N=2$  a counterexample of a $W$ with sub-quadratic growth is given in \cite{sverak1991}. If $W$ is quadratic and $N\ge 3$, then various counterexamples were given, starting with that in  \cite{terpstra1939} reinterpreted in \cite{ball1985}. In the case $N=2$ a rather tricky counterexample with super-quadratic growth is  provided in \cite[Theorem 5.51]{dacorogna2008}  with prior relevant references therein. 

In this note we propose a rather simple counterexample which holds true in any dimension $N\ge 3$ and provides a $W^{1,p}$-quasiconvex function $W$ with $p>2 (N-1)$ which is not polyconvex. As far as we know,  it is the first  example that involves functionals with super-quadratic growth in dimension $N\ge 3$.

\section{An example}

Consider the quadratic form $E$ from $\R^{N\times N}$ to $\R$ defined as
$$
E(\sigma) := (N-1){\rm tr}(\sigma^T\sigma)-({\rm tr}(\sigma))^2.
$$
It is a direct consequence of the theory of compensated compactness that, since  $E$ is non-negative on matrices $\sigma$ of rank strictly less than $N$, the associated mapping $\es$ defined as
$$
\es(\sigma):=\int_\Om E(\sigma) dx
$$
is sequentially weakly lower semi-continuous  on $\Sigma_q:=\left\{\sigma\in L^q(\Om;\R^{N\times N}):{\rm div\;}\sigma=0\right\}$ for $q>2$; see \cite{tartar1985} detailed in \cite[Lemma 21.4, (21.27) and Lemma 21.5]{tartar2009}. Note that taking $q>2$ in lieu of $q=2$ permits one to go from sequential weak-$\star$ lower semi-continuity of $\sigma\mapsto E(\sigma)$ as bounded measures on $\Om$ to sequential weak lower semi-continuity of $\es$ on $W^{1,q}(\Om;\R^{N\times N})$.

Now we consider the cofactor mapping 
$$
\ph\in W^{1,(N-1)q}(\Om;\R^N)\mapsto {\rm cof}\nabla \ph \in L^q(\Om; \R^{N\times N})
$$
where ${\rm cof}\xi:= {\rm adj}_{N-1}\xi$. As  mentioned earlier, that mapping is sequentially weakly continuous, that is that
$$
\ph_n\stackrel{\rm weak}{\weak} \ph \mbox{ in } W^{1,(N-1)q}(\Om;\R^N) \quad\Longrightarrow \quad{\rm cof}\nabla \ph_n \stackrel{\rm weak}{\weak}
{\rm cof}\nabla \ph \mbox{ in } L^q(\Om; \R^{N\times N}).
$$
But, precisely because ${\rm cof}\nabla \ph$ is a null Lagrangian,
$$
{\rm div\;}{\rm cof}\nabla \ph_n=0,
$$
so that ${\rm cof}\nabla\ph_n\in \Sigma_q$. Thus, by the sequential weak lower semi-continuous character of $\es$, we conclude that
$
\ph \in W^{1,(N-1)q}(\Om;\R^N)\mapsto \es({\rm cof}\nabla\ph) \mbox{ is sequentially weakly lower semi-continuous}
$
for $q>2$, or, equivalently,    that 
\bel{7}
W(\xi):= (N-1) {\rm tr}(({\rm cof }\xi)^T{\rm cof }\xi)-({\rm tr}({\rm cof }\xi))^2
\ee
is $W^{1,(N-1)q}$-quasiconvex since it obviously satisfies \eqref{2} with $p=(N-1)q$.

If $W$ was polyconvex  then, by \eqref{6} and the fact that any convex function with values in $\overline \R$ is bounded below by an hyperplane, we would have that, for some $a$ and some $b>0$,
\bel{8}
W(\xi) \ge a-b\left(\sum_{i=1}^{N}|{\rm adj}_i\xi|\right)
\ee
where, say, $|{\rm adj}_i\xi|$ denotes the Frobenius norm of ${\rm adj}_i\xi$. Take $\xi=t \ii_N$ where $\ii_N$ is the identity matrix on $\R^N$. Then we would obtain from \eqref{8} that, for $t$ large enough,
\bel{9}
W(t\ii_N) \ge a-Nb t^N.
\ee
However, recalling the definition \eqref{7} of $W$,
$$
W(t\ii_N)= (N-1) {\rm tr}(({\rm cof \;} t\ii_N)^T{\rm cof\;} t\ii_N)-({\rm tr}({\rm cof\; } t\ii_N))^2=(N-1)Nt^{2N-2}-N^2t^{2N-2}=-Nt^{2N-2},
$$
which contradicts the estimate \eqref{9} for $N\ge 3$.

\begin{remark} In finite elasticity the energy $W$ should be frame indifferent, that is that it should satisfy
$W(R\xi)=W(\xi)$ for all $R\in SO(N)$. Unfortunately, this is not so for our counterexample because, although
${\rm cof}R\xi =R {\rm cof} \xi$ so that the term ${\rm tr}(({\rm cof }\xi)^T{\rm cof }\xi)$ remains invariant, 
 the term ${\rm tr}(R{\rm cof }\xi)$ may differ from  ${\rm tr}({\rm cof }\xi)$. As an aside, a recent example of a three-dimensional   rank-one, but not quasiconvex
function that  satisfies frame indifference can be found in \cite{conti.dolzmann.dondl2026}.
\end{remark}

\section*{Statement and declarations:}
  Data sharing not applicable to this article as no datasets were generated or analyzed during the current study. No AI agents or LLM's were used in this work.

\bibliographystyle{plain}

\end{document}